\documentclass[11pt,a4paper]{amsart}
\usepackage[T1]{fontenc}
\usepackage[utf8]{inputenc}
\usepackage{lmodern}
\usepackage{amsmath,amssymb,amsthm,mathtools}
\usepackage[a4paper,left=27mm,right=27mm,top=26mm,bottom=27mm]{geometry}
\usepackage{microtype}
\usepackage{needspace}
\usepackage{xcolor}
\usepackage[colorlinks=true,linkcolor=blue!45!black,citecolor=blue!45!black,urlcolor=blue!45!black]{hyperref}
\newtheorem{theorem}{Theorem}[section]
\newtheorem{lemma}[theorem]{Lemma}
\newtheorem{corollary}[theorem]{Corollary}
\newtheorem{claim}{Claim}
\newcommand{\E}{\mathbb{E}}
\newcommand{\PP}{\mathbb{P}}

\newcommand{\cE}{\mathcal{E}}
\newcommand{\listofcols}{\mathcal{C}}
\newcommand{\Bnd}{2^{\,t-(\log_2 t)^2/1000}}
\newcommand{\lead}[1]{\par\smallskip\noindent\textbf{#1.}\enspace\ignorespaces}

\title[The bipartite Ramsey number of $K_{t,t}$]{The bipartite Ramsey number of $K_{t,t}$ is at most\\
$2^{t-(\log_2 t)^2/1000}$ for sufficiently large $t$}
\author[Y.~Person]{Yury Person}
\address{Institut f\"ur Mathematik, Technische Universit\"at Ilmenau, 98684 Ilmenau, Germany}
\email{yury.person@tu-ilmenau.de}
\date{30 December 2026}
\hypersetup{
  pdftitle={The bipartite Ramsey number of K(t,t) is at most 2\string^(t-(log2 t)\string^2/1000) for sufficiently large t},
  pdfauthor={Yury Person}
}

\begin{document}
\begin{abstract}
Let $b_q(t)$ be the least integer $N$ such that every $q$-coloring of the
edges of $K_{N,N}$ contains a monochromatic copy of $K_{t,t}$.
We prove that $b_2(t)\le 2^{t-(\log_2 t)^2/1000}$ for all sufficiently
large $t$. More generally, for every fixed integer $q\ge 2$ and all
sufficiently large $t$,
\[
 b_q(t)\le q^{\,t-(\log_2 t)^2/(1000h_q^2)},
 \qquad h_q=\left\lceil(q/2)^{3/2}\right\rceil .
\]
For each fixed $0<\delta<1$ we give an explicit constant $c_\delta>0$
such that, for all sufficiently large $t$, every bipartite graph of
density at least $\delta$ with $N\ge\delta^{-t+c_\delta(\log_2 t)^2}$
vertices in each class contains $K_{t,t}$. For the Zarankiewicz number
we obtain $z(N,N;t,t)<N^{2-1/(t-(\log_2 t)^2/1000)}$ uniformly for
$2^{t/2}\le N\le 2^t$ and all sufficiently large $t$.
\end{abstract}

\maketitle

\section{Introduction}

Beineke and Schwenk~\cite{BeinekeSchwenk1976} introduced a bipartite
version of the classical Ramsey problem~\cite{Ramsey1930}. For positive
integers $s\le t$, let $b(s,t)$ be the smallest integer $N$ such that
every red--blue coloring of the edges of $K_{N,N}$ contains a
monochromatic copy of $K_{s,t}$, with the part of size $s$ in either
vertex class. We write $b_2(t)=b(t,t)$ and, more generally, denote by
$b_q(t)$ the corresponding diagonal bipartite Ramsey number for $q$
colors.

The connection with the Zarankiewicz problem was developed by
Irving~\cite{Irving1978}. Let $z(N,N;t,t)$ be the maximum number of
edges in a bipartite graph with $N$ vertices in each class and no copy
of $K_{t,t}$. Since a largest color class has at least $N^2/q$ edges,
\[
 z(N,N;t,t)<N^2/q \quad\Longrightarrow\quad b_q(t)\le N.
\]
The common-neighbor count of K\H{o}v\'ari, S\'os and Tur\'an~\cite{KST1954}
gives
\[
 z(N,N;t,t)\le (t-1)^{1/t}N^{2-1/t}+(t-1)N
\]
and hence $b_q(t)=O_q(tq^t)$ for fixed $q$.

Beineke and Schwenk conjectured that $b(s,t)=2^s(t-1)+1$.
Irving~\cite[Corollary~3.3]{Irving1978} disproved this conjecture by
showing that $b(4,4)\le48$. The diagonal bound attributed to Irving
by Conlon~\cite[Section~1]{Conlon2008} implies $b_2(t)<t2^{t-1}$ for $t\ge21$.
Thomason~\cite{Thomason1982} proved that $b(s,t)\le 2^s(t-1)+1$.
Conlon~\cite[Theorem~2]{Conlon2008} showed that, for $t\ge s$,
\[
 b(s,t)\le (1+o_{s\to\infty}(1))\,2^s(t-s+2\log_2 s).
\]
In particular, $b_2(t)\le (1+o(1))2^{t+1}\log_2 t$.
As Conlon notes in~\cite[Section~4]{Conlon2008}, his proof of the
diagonal bound can be viewed as a reworking of the method of
F\"uredi~\cite{Fueredi1996}.
For fixed $q$, the same argument gives $b_q(t)=O_q(q^t\log t)$,
as observed by Gladkova~\cite[Appendix~A]{Gladkova2024}.

On the other hand, Hattingh and Henning~\cite{HattinghHenning1998}
used the Lov\'asz local lemma to prove
\begin{equation}\label{lower}
 b_2(t)\ge\left(\frac{\sqrt{2}}{e}-o(1)\right)t2^{t/2}.
\end{equation}

Mubayi~\cite{Mubayi2026} removed the logarithmic factor in the upper
bound, proving that $b_2(t)\le 2^{t+81}$. More generally, he showed
that a bipartite graph of edge density $\delta\in(0,1)$ with $N$
vertices in each class contains $K_{t,t}$ if
\[
 N\ge C_\delta\delta^{-t},\qquad C_\delta=2^{41}[\delta(1-\delta)]^{-20}.
\]
Independently, we proved~\cite{Person2026} that for
$0<\delta\le1/2$ it suffices to have density at least $\delta$ and
at least $128\delta^{-t}$ vertices in each class. In particular,
$b_q(t)\le128q^t$ for all $q\ge2$ and $t\ge1$.

Here we further improve the bound significantly by showing,  for every fixed $q\ge2$, that the ratio $q^t/b_q(t)$ grows
faster than any fixed power of $t$. We start with the two-color case. We identify a bipartite graph with its zero-one matrix, whose
rows and columns correspond to the two vertex classes. Its density
is the proportion of entries equal to one.

\begin{theorem}\label{main}
For every sufficiently large integer $t$, an $N\times N$ zero-one
matrix of density at least $1/2$ contains an all-one $t\times t$
submatrix whenever
\[
 N\ge \left\lfloor\Bnd\right\rfloor.
\]
Consequently,
\[
 b_2(t)\le\Bnd.
\]
\end{theorem}

For the last assertion, take $N=\lfloor\Bnd\rfloor$ and consider
the matrix of a largest color class. 

The argument in~\cite{Person2026} alternates between the two vertex
classes. Here we first choose a rectangular matrix with almost all the columns
we need. We then add columns in several rounds, keeping enough common
rows for the next round. The main point is to add logarithmically many
columns at a time.

\subsection{Organization of the paper}
We outline the proof in Section~\ref{overview} and construct the
starting rectangle in Section~\ref{lists}. Section~\ref{finish} contains
the proof of Theorem~\ref{main}. In Section~\ref{bounds} we extend the
argument to arbitrary fixed densities and derive bounds for Zarankiewicz
numbers and multicolor bipartite Ramsey numbers. 

\section{Proof overview}\label{overview}

We call a row \emph{common} to a set of columns if it has a one in each
of them, and define common columns analogously. Put
$k=\lfloor(\log_2 t)/25\rfloor$ and $K=k^2$.
Lemma~\ref{start} gives $t-K$ columns with at least $2t$ common rows.
We add the missing $K$ columns in $k$ rounds of $k$ columns.

At the start of round $i$ we have $t+B$ common rows, where
$B=B_{i-1}$ is the surplus defined in Section~\ref{finish}.
A new column \emph{misses} a row if its entry there is zero. Adding $k$ columns costs the
union of their misses. 

Call a new column \emph{light} if it misses at most
$7B/8$ of the $t+B$ rows. The key is to count light columns that
are one on a random set of $t-2K$ rows. We show that the expected
count exceeds $t$.

In each light column mark $B/(16k)$ misses, or all of them if there
are fewer. For each such column, a random set of $7B/8$ rows is at
least as likely to contain all its unmarked misses as the original
sample is to avoid all its misses. Summing these probabilities shows
that one set of $7B/8$ rows contains the unmarked misses of $k$
columns. Discarding this set and the marked misses costs at most
$7B/8+k\cdot B/(16k)=15B/16$ rows, leaving a surplus of at least $B/16$.

\section{Choosing the starting rectangle}\label{lists}

\begin{lemma}[A starting rectangle]\label{start}
Let $t$ be a sufficiently large integer, $k=\lfloor(\log_2 t)/25\rfloor$
and $K=k^2$. In an $N\times N$ zero-one matrix of density at least
$1/2$ with $N\ge\lfloor\Bnd\rfloor$, call a column \emph{eligible} if it has at
least $2N/5$ ones. Then there are $t-K$ distinct eligible columns with
at least $2t$ common rows such that every $t-2K$ of their common rows
have at least $3t$ common eligible columns.
\end{lemma}
\begin{proof}
Put $L=\log_2 t$. For large $t$ we have
\begin{equation}\label{slack}
 N\ge 2^{t/2},\qquad N2^{-(t-K)}\ge t^3,\qquad N^{K-1}>(18t)^t .
\end{equation}
Indeed, taking the integer part costs at most a factor of two, so
$N\ge 2^{t-L^2/1000-1}\ge 2^{t/2}$ for large $t$. Since
$K/L^2\to 1/625>1/1000$, we have
$K-L^2/1000-1>3L$ eventually. This gives the second bound.
The last follows from the first since $(K-1)/2>\log_2(18t)$.

There are $M\ge N/6$ eligible columns, since
$N^2/2\le MN+(N-M)2N/5$. Their density is at least $1/2$.
Write $\listofcols(R)$ for the list of eligible columns common to
the rows in $R$.

The following argument is an instance of \emph{dependent random choice}, see e.g. this survey~\cite{FoxSudakov2011}. Draw $m=t-K$ eligible columns independently and
uniformly with replacement, and let $X$ count their common rows.
If $p_i$ is the fraction of eligible columns with a one in row $i$,
then row $i$ is common with probability $p_i^m$. By linearity of
expectation and Jensen's inequality for the convex function
$x\mapsto x^m$ on $[0,1]$,
\[
  \E X=\sum_{i=1}^{N}p_i^m
   \ \ge\ N\left(\frac1N\sum_{i=1}^{N}p_i\right)^m
   \ \ge\ N2^{-m}\ \ge\ t^3 .
\]

Each pair of draws agrees with probability $1/M$, so the probability
of any repetition is at most $\binom m2/M\le 3t^2/N$. We denote this event by $\cE_1$.

Now fix a set $R$ of $t-2K$ rows with $|\listofcols(R)|<3t$.
They can all be common rows only if all $m$ draws land in this short
list. We denote by $\cE_2$ the event that there exists a set $R$ of $t-2K$ rows with $|\listofcols(R)|<3t$.
The union bound yields
\[
\PP[\cE_2]\le  \binom{N}{t-2K} \left(\frac{3t}{M}\right)^m<  N^{t-2K}\left(\frac{3t}{M}\right)^m
   \le \frac{(18t)^m}{N^K}<\frac1N
\]
by~\eqref{slack}.
 Since $X\le N$, setting $X$ to zero on $\cE_1\cup \cE_2$ gives the mean $\E\, X\cdot 1_{(\cE_1\cup \cE_2)^c}\ge t^3-3t^2-1>3t$.
Some outcome therefore has the required properties. 
\end{proof}

\section{Proof of Theorem~\ref{main}}\label{finish}

\begin{proof}
Suppose the matrix contains no $t\times t$ submatrix of all ones, which we refer as a \emph{square}. Take the $t-K$ columns given
by Lemma~\ref{start} and keep its notation. The lemma gives a lower
bound $2t$ on the number of eligible columns common to any $t-2K$ rows
of the starting rectangle. The absence of a square gives an upper
bound of common eligible columns for slightly smaller row sets anywhere in the matrix.

\begin{claim}\label{upper}
Every set of $t-6K$ rows has fewer than $t\cdot 3^{6K}$ common eligible columns.
\end{claim}
\begin{proof}[Proof of Claim~\ref{upper}]
Fix such a set $S$ and write $\listofcols(S)$ for the list of eligible columns common to $S$.
Add $6K$ rows uniformly without replacement from the rest of the matrix. At each draw a column still in the list
survives with probability at least $(2N/5-t)/N\ge1/3$, since an eligible columns contains at least $2N/5$ ones and 
and $N\ge 2^{t/2}$. The expected final list size is therefore at
least $|\listofcols(S)|\,3^{-6K}$. It is always less than $t$,
since the final set has $t$ rows.
\end{proof}

Next we proceed in rounds. We add $k$ columns in each round. After $i$ rounds we aim to have
$t-K+ik$ columns and $t+B_i$ common rows (which form an all-ones rectangular submatrix), where
\[
                B_i=16^{k+1-i}K \qquad (0\le i\le k).
\]
For $i=0$, Lemma~\ref{start} gives us $t-K$ columns with at least
$2t$ common rows. We retain $t+B_0$ of these rows, since
$B_0=2^{4k}\cdot16k^2\le2^{5k}\le t$ for large $k$ (recall $k=\lfloor(\log_2 t)/25\rfloor$).

Fix $1\le i\le k$. Suppose that after $i-1$ rounds we have chosen
$t-K+(i-1)k<t$ columns and retained a set $U$ of $t+B_{i-1}$ common
rows. In round $i$ we consider only unused eligible columns.

\begin{claim}\label{step}
We can add $k$ distinct columns and retain at least $t+B_i$ common rows in $U$.
\end{claim}
\begin{proof}[Proof of Claim~\ref{step}]
Write $B=B_{i-1}$. Then $16k\mid B$ and
$256K=B_{k-1}\le B\le B_0\le 2^{5k}<t$.
Put $v=7B/8$ and $a=B/(16k)$. Call a column \emph{light} if it
misses at most $v$ rows of $U$, and \emph{heavy} otherwise, where a column misses a row if its entry there is zero.

\lead{Step 1. Count light columns on a random set of rows}
Let $R$ consist of the first $t-2K$ rows in a uniformly random ordering of $U$.
Since every row of $U$ is common to the starting columns,
Lemma~\ref{start} gives at least $3t$ eligible columns that are one
on $R$. Fewer than $t$ have been used, so at least $2t$ remain.

To bound the contribution from heavy columns, first expose the
initial $t-6K$ rows $S$. By Claim~\ref{upper}, fewer than
$t\cdot 3^{6K}$ unused eligible columns are one on $S$. A surviving heavy
column has all its misses among the $B+6K$ unexposed rows. The
fraction of ones there is at most
\[
      \frac{B/8+6K}{B+6K}\le \frac18+\frac{6K}{B}\le\frac16 .
\]
Each successful draw only decreases this fraction. Thus, conditioned 
on $S$, the expected number of heavy columns surviving the next $4K$
draws is at most
\[
             t\cdot 3^{6K}\cdot 6^{-4K}=t(9/16)^K<t .
\]
It follows that the expected number of light columns that are one on $R$ exceeds $t$.

\lead{Step 2. Find a common set of rows to discard}
For each light column $y$, let $D_y$ be the set of rows it misses in $U$.
Mark any $a$ of these misses as exceptions, or all of them if there
are fewer. Write $D'_y$ for the remaining misses. Now choose a single set $V$
uniformly among the $v$-subsets of $U$. For each light column $y$ we claim that
\begin{equation}\label{compare}
        \PP(D'_y\subseteq V)\ \ge\ \PP(D_y\subseteq U\setminus R)
        =\PP(y\text{ is one on }R).
\end{equation}
Put $n=t+B$ and $w=|D_y|$. If $w\le a$, then $D'_y$ is empty and the
claim is immediate. Otherwise $a<w\le v$. Since $U\setminus R$ is a
uniform $(B+2K)$-subset of $U$, symmetry gives
\[
 \PP(D'_y\subseteq V)=\frac{\binom v{w-a}}{\binom n{w-a}}
 \ge\frac{1}{\binom n{w-a}},\qquad
 \PP(D_y\subseteq U\setminus R)=\frac{\binom{B+2K}w}{\binom nw}
 \le\frac{2^{B+2K}}{\binom nw}.
\]
Comparing the denominators in the lower and upper bounds for the probabilities above yields
\[
 \frac{\binom nw}{\binom n{w-a}}
 =\prod_{j=0}^{a-1}\frac{n-w+j+1}{w-j}
 \ge (t/B)^a \ge 2^{20ka}=2^{5B/4}\ge 2^{B+2K},
\]
since  $t\ge2^{25k}$, $B\le2^{5k}$ and the choice of $a$. 
 This proves~\eqref{compare}.

Summing~\eqref{compare} over all light columns and using Step~1, we
find that the expected number of light columns $y$ with $D'_y\subseteq V$
exceeds $t$. Hence we can choose $k$ distinct light columns whose
unmarked misses all lie in the same set $V$. Only their marked misses
can lie outside $V$, so together they miss at most $v+ka=15B/16$
rows. This leaves at least $t+B/16=t+B_i$ common rows in $U$.
\end{proof}

Keeping exactly $t+B_i$ common rows completes the induction step.
After $k$ rounds we have $t-K+k^2=t$ columns and $t+B_k=t+16K$
common rows for these columns, a contradiction.
\end{proof}

\section{Zarankiewicz and multicolor bipartite Ramsey bounds}\label{bounds}

In matrix terminology, $z(N,N;t,t)$ is the maximum number of ones in
an $N\times N$ zero-one matrix with no all-ones $t\times t$ submatrix.
The following result extends Theorem~\ref{main} to any fixed density.

\begin{theorem}[Arbitrary fixed density]\label{density}
Fix $0<\delta<1$ and put $h=\lceil(2\delta)^{-3/2}\rceil$.
For all sufficiently large integers $t$ and every positive integer $N$,
\[
 N\ge \left\lfloor\delta^{-t+(\log_2 t)^2/(1000h^2)}\right\rfloor
 \quad\Longrightarrow\quad z(N,N;t,t)<\delta N^2.
\]
\end{theorem}
\begin{proof}
Let $N$ satisfy the stated lower bound and suppose that an $N\times N$
matrix of density at least $\delta$ contains no square.
We adapt the proof of Theorem~\ref{main}. Put $k=\lfloor(\log_2 t)/(25h)\rfloor$
and $K=k^2$. Call a column eligible if it has at least $4\delta N/5$ ones.
If $M$ is the number of eligible columns, then
$\delta N^2\le MN+(N-M)4\delta N/5$, so $M\ge\delta N/5$.
The density on the eligible columns is at least $\delta$.
Put $D_\delta=(\log_2 t)^2/(1000h^2)$. Since
$K/(\log_2 t)^2\to 1/(625h^2)$ and $\delta$ is fixed, for large $t$ we have
\[
 N\delta^{t-K}\ge \tfrac12(1/\delta)^{K-D_\delta}\ge t^3.
\]
Also $N\ge (1/\delta)^{t/2}$. As in the proof of Lemma~\ref{start},
the probability of a repeated draw is $O_\delta(t^2/N)$, while the
probability that some $t-2K$ common rows have fewer than $3t$ common
eligible columns is at most $(15t/\delta)^{t-K}/N^K<1/N$.
As before, discarding the two unfavourable events ($\cE_1$ and $\cE_2$) leaves more than $2t$ common
rows in expectation. This gives the starting rectangle.

\Needspace{5\baselineskip}
In the proof of Claim~\ref{upper} the survival probability
at each draw is at least $4\delta/5-t/N\ge 2\delta/3$, so every set of $t-6K$
rows has fewer than $t(3/(2\delta))^{6K}$ common eligible columns.

\Needspace{6\baselineskip}
Set $B_i=(16h)^{k+1-i}K$ for $0\le i\le k$. In round $i$ we have
$B=B_{i-1}$. Then $16hk\mid B$ and
\[
  (16h)^2K\le B\le B_0=(16h)^{k+1}k^2\le 2^{5hk}\le t.
\]
Indeed, $\log_2(16h)<5h$ and $k$ is sufficiently large in terms of $h$.
In the proof of Claim~\ref{step} take $v=(1-1/(8h))B$ and $a=B/(16hk)$.
In Step~1 the fraction of ones left in a surviving heavy column is at
most $1/(8h)+6K/B\le 1/(6h)$. Thus the expected heavy contribution is
at most
\[
 t\left(\frac{3}{2\delta}\right)^{6K}(6h)^{-4K}
 \le t(9/16)^K<t .
\]
Here we used $h^4\ge (2\delta)^{-6}$. Thus the expected number of
light columns that are one on $R$ again exceeds $t$.

For Step~2, $t\ge 2^{25hk}$ gives $t/B\ge 2^{20hk}$, so
\[
 (t/B)^a\ge 2^{20hka}=2^{5B/4}\ge 2^{B+2K}.
\]
Hence~\eqref{compare} holds with the new values of $v$ and $a$.
Summing as before gives $k$ columns whose unmarked misses all lie in
a single set of $v$ rows. They leave a surplus of at least
$B-v-ka=B/(16h)=B_i$. After $k$ rounds we have a square, a contradiction.
\end{proof}

\begin{corollary}[A uniform Zarankiewicz bound]\label{cor:uniform}
For all sufficiently large integers $t$ and every integer $N$ with
$2^{t/2}\le N\le 2^t$,
\[
 z(N,N;t,t)< N^{\,2-\tfrac{1}{t-(\log_2 t)^2/1000}}.
\]
\end{corollary}

\begin{corollary}[Multicolor bipartite Ramsey numbers]\label{cor:multi}
For every fixed integer $q\ge 2$ and all sufficiently large integers $t$,
\[
 b_q(t)\le q^{\,t-(\log_2 t)^2/(1000h_q^2)},
 \qquad h_q=\left\lceil (q/2)^{3/2}\right\rceil .
\]
\end{corollary}

\section*{AI disclosure}
The proof was found by ChatGPT in the course of numerous conversations with me. At an earlier stage, Claude suggested recording the set of rows missed by each new column and looking for a common core among these sets. I also used ChatGPT to help rewrite and simplify the arguments. I checked all the proofs.

\bibliographystyle{amsplain}
\bibliography{references}

\end{document}